\documentclass{amsart}
\usepackage{amssymb}
\usepackage{mathrsfs}
\usepackage{graphicx}
\usepackage{comment}
\usepackage{rotating}

\newcommand{\nni}{\noindent}
\newcommand{\be}{\begin{equation}}
\newcommand{\ee}{\end{equation}}
\newcommand{\ba}{\begin{align}}
\newcommand{\ea}{\end{align}}

\newtheorem{theorem}{Theorem}[section]

\newtheorem{lemma}{Lemma}[section]

{\begin{list}{}{%
\settowidth{\labelwidth}{\textsf{{\it #1.}}}%
\setlength{\labelsep}{4mm}%
\setlength{\leftmargin}{\labelwidth}%
\addtolength{\leftmargin}{\labelsep}%
}}%
{\end{list}}

\def\om{\omega}
\def\beq{\begin{equation}}\def\enq{\end{equation}}

{\begin{list}{}{%
\settowidth{\labelwidth}{\textsf{{\it #1.}}}%
\setlength{\labelsep}{2mm}%
\setlength{\leftmargin}{\labelwidth}%
\addtolength{\leftmargin}{\labelsep}%
\addtolength{\leftmargin}{4mm}%
\setlength{\itemsep}{6pt}%
\setlength{\listparindent}{0pt}%
\setlength{\topsep}{3pt}%
}}%

\title[Integer group determinants and subgroups]{An integer group determinant need not be an integer subgroup determinant.}

\author[B. Paudel]{Bishnu Paudel}
\address{Mathematics and Statistics Department\\
University of Minnesota Duluth\\
Duluth, MN 55812, USA}
\email{bpaudel@d.umn.edu}

\author[C. Pinner]{Chris Pinner}
\author[C. Spencer]{Craig Spencer}
\address{ Department of Mathematics\\
         Kansas State University\\
         Manhattan, KS 66506, USA}
\email{pinner@math.ksu.edu \& cvs@ksu.edu}


\date{\today}
\begin{document}

\begin{abstract}
It has been conjectured that every integer group determinant of a finite group
is also an integer group determinant of each of its subgroups.
We provide here a counterexample; $-71$ is an integer group determinant for $C_7\rtimes (Q_8\times C_3)$ but not for $Q_{56}$.

\end{abstract}

\maketitle

\section{Introduction}
Determining the integer group determinants for a particular finite group  $G$ can become difficult even for quite small groups. Here we shall think of the integer group determinant as being defined on 
the group ring $\mathbb Z[G]$
$$ D_{G}\left(\sum_{g\in G}a_g g \right) =\det \left( a_{g_ig_{j}^{-1}}\right), $$
and define
$$ S(G)=\left\{ D_{G}\left(\sum_{g\in G} a_g g \right)\; :\; a_g\in \mathbb Z\right\}. $$
A complete description of $S(G)$  has now  been obtained for all $|G|<20$ 
(with $p$ denoting a prime, see \cite{Newman1,Laquer} for the cyclic groups $C_p$,  $C_{2p}$,  \cite{Mahoney2,dihedral} for the dihedral groups $D_{2p}, D_{4p}$, \cite{smallgps} for the remaining groups of order at most 14, \cite{bishnu15} for $C_{15}$, \cite{Yamaguchi9} for references on groups of order 16, and \cite{bishnu3} for $|G|=18$). In all cases it was observed that the integer group determinants for a group seemed to be contained in the integer group determinants of its subgroups
\be \label{conjecture} H\leq G \quad \Rightarrow \quad S(G)\subseteq S(H), \ee
so it was tempting to believe that this might always be the case.
In \cite{bishnu2} it was proved that 
$$ S(C_2 \times H) \subseteq S(H), $$
and in \cite{Yamaguchi} that \eqref{conjecture} holds whenever $H$ is abelian.
As noted in \cite{bishnu3}, a counterexample would have to have $|G|\geq 24$. 

Motivated by properties in \cite{Hof}, ChatGPT-6.3 Astra was, however, able to 
construct a counterexample to \eqref{conjecture}  using SmallGroup(168,7). This is the group
$$ G=C_7 \rtimes \left( Q_8 \times C_3\right), $$
where we take
$$ C_7=\langle a \; \vert \; a^7=1 \rangle, \quad Q_8=\langle i,j\; \vert \; i^4=1, i^2=j^2, jij^{-1}=i^{-1}\rangle, \quad C_3=\langle t \; \vert \; t^3=1 \rangle. $$
Inside $G$ we have that $t$ commutes with $i,j$,  and the action of  $i,j,t$ on $a$ is
$$  iai^{-1}=a,\quad jaj^{-1}=a^{-1}, \quad tat^{-1}=a^2.  $$
Notice that this has the subgroup
$$ H=\langle a,i,j\rangle   $$
of order 56. Since $a$ and $i$ commute and have coprime orders 7 and 4, respectively, $r=ai$ has order 28. We have
$$r^{14}=i^2=j^2,   \quad jrj^{-1}=j(ai)j^{-1}=jaj^{-1}jij^{-1}=a^{-1}i^{-1}=r^{-1}, $$
and $H=\langle r,j \; \vert \; r^{28}=1,\; j^2=r^{14},\;  jrj^{-1}=r^{-1}\rangle =Q_{56}$.
We will show for these groups that $-71$ is an integer group determinant for $G$ but not for $H$.
\vskip2ex

It remains an open problem to determine under which additional conditions \eqref{conjecture} does hold. Since $H$ is the kernel of the natural projection $G\rightarrow C_3$, our example shows that normality of $H$ does not suffice.

\section{$-71$ is a group determinant for   $C_7\rtimes (Q_8\times C_3)$}

We recall the Frobenius \cite{Frob} factorisation of the group determinant in terms of the 
irreducible representations $\widehat{G}$ for $G$ (see also \cite{conrad2,book}).
$$ D_G\left(\sum_{g\in G}a_g g \right)=\prod_{\rho \in \widehat{G}} \det \left( \sum_{g\in G} a_g\rho(g)\right)^{\deg{\rho}}. $$

An element in the group ring for our  $G$ can be written in the form
\be \label{form}  \sum_{0\leq w\leq 2} \sum_{0\leq v\leq 1} \sum_{0\leq u\leq 3} \left( \sum_{0\leq r\leq 6} c_{w,v,u,r}a^r\right) i^uj^vt^w,\quad c_{w,v,u,r}\in \mathbb Z. \ee

ChatGPT-6.3 Astra provided us with the following assignment of coefficients $c_{w,v,u,r}$ to achieve the group determinant $-71$.
The first three columns give $(w,v,u)$. The other seven give $c_{w,v,u,r}$ in increasing order of $r$. For example, the first row contributes $-2+2a+3a^2-5a^4+4a^5-4a^6$.
\begin{center}
\renewcommand{\arraystretch}{1.08}\setlength{\arraycolsep}{10pt}
$\begin{array}{ccc|rrrrrrr}
 \hline
 w&v&u& r=0 &1&2&3&4&5&6\\ \hline
0 & 0 & 0 & -2 & 2 & 3 & 0 & -5 & 4 & -4 \\
0 & 0 & 1 & -2 & 0 & 2 & -2 & 1 & -1 & -1 \\
0 & 0 & 2 & 2 & -4 & 0 & -1 & 4 & -5 & 1 \\
0 & 0 & 3 & 2 & -2 & 0 & 0 & 0 & -2 & -1 \\[2pt]
0 & 1 & 0 & 0 & -1 & 1 & -3 & 1 & -1 & 0 \\
0 & 1 & 1 & -1 & -1 & 2 & -1 & 0 & -4 & 2 \\
0 & 1 & 2 & -1 & 0 & -1 & 1 & -1 & 0 & -1 \\
0 & 1 & 3 & -1 & 1 & -3 & 1 & -2 & 4 & -3 \\
\hline
1 & 0 & 0 & -4 & 4 & 1 & -4 & -1 & 2 & -1 \\
1 & 0 & 1 & -2 & 3 & 0 & -4 & -1 & 2 & -1 \\
1 & 0 & 2 & 3 & -5 & -5 & 8 & -1 & -2 & -1 \\
1 & 0 & 3 & 0 & -2 & -3 & 4 & 0 & -2 & 0 \\[2pt]
1 & 1 & 0 & 1 & -1 & -2 & 1 & -2 & -1 & 1 \\
1 & 1 & 1 & 1 & 0 & -3 & 6 & -3 & -3 & -1 \\
1 & 1 & 2 & -1 & 0 & 0 & -1 & 0 & 0 & -1 \\
1 & 1 & 3 & -2 & 0 & 3 & -8 & 2 & 2 & 0 \\
\hline
2 & 0 & 0 & 0 & -1 & -2 & 0 & -4 & 3 & 1 \\
2 & 0 & 1 & 2 & -1 & -1 & -2 & -2 & -2 & 3 \\
2 & 0 & 2 & -2 & -1 & 1 & -1 & 1 & 2 & -3 \\
2 & 0 & 3 & -2 & -1 & 0 & 0 & 0 & 2 & -2 \\[2pt]
2 & 1 & 0 & -1 & 0 & 1 & -3 & 1 & 0 & -1 \\
2 & 1 & 1 & -5 & 2 & 1 & -1 & -1 & 1 & 0 \\
2 & 1 & 2 & 0 & -1 & -1 & 1 & -1 & -1 & 0 \\
2 & 1 & 3 & 4 & -3 & -2 & 1 & 0 & -3 & 0 \\
 \hline
\end{array}$
\end{center}
\vskip2ex

\subsection{The degree-one characters} Notice from the group relations that a degree-one group character $\chi$ has 
$$ \chi(t)^3=1,\quad \chi(a)=1, \quad \chi(i)^2=1,\quad \chi(j)^2=1 $$
and we have  the 12 linear factors of a $C_2 \times C_2\times C_3$ determinant from putting in
$$\chi(a)=1, \quad \chi(i)=\pm 1, \quad \chi(j)=\pm 1, \quad \chi(t)=1,\om_3,\om_3^2, \quad \om_n:=e^{2\pi \text{i}/n}. $$
Since the first row sums to $-2,$ and every other row sums to $-3,$ these contribute
$$ \prod_{i=\pm 1}\prod_{j=\pm 1}\prod_{t=1,\om_3,\om_3^2}\left( 1 -3(1+i+i^2+i^3)(1+j)(1+t+t^2)\right) = 1-3\cdot 4\cdot 2\cdot 3 =-71.$$

\subsection{The degree-two representations}
We have three degree-two  representations
$$ \sigma_k(a)=I_2,\quad \sigma_k(i)=\begin{pmatrix}\text{i} & 0 \\ 0  & -\text{i}\end{pmatrix},\quad 
\sigma_k(j)=\begin{pmatrix} 0 & 1 \\ -1  & 0 \end{pmatrix},\quad \sigma_k(t)=\begin{pmatrix} \om_3^k & 0 \\ 0  & \om_3^k \end{pmatrix},$$
for  $k=0,1,2$, where $I_n$ is the $n\times n$ identity matrix.
Since  $\sigma_k(j)$ exchanges the two eigenlines of $\sigma_k(i)$, each representation is irreducibile. The distinct scalars $\om_3^k$ in the  $\sigma_k(t)=\om_3^kI_2$ show that these representations are pairwise inequivalent. Since the first row sums to $-2$ and every other row sums  to $-3$, and $\sigma_k(i)^2=-I_2,$ we get 
\begin{align*}
\det  & \left( I_2   -3 \left(I_2+\sigma_k(i)+\sigma_k(i)^2+\sigma_k(i)^3\right)(I_2+\sigma_k(j))(I_2+\sigma_k(t)+\sigma_k(t)^2)\right) \\
  &  = \det I_2 =1
\end{align*}
and the degree-two representations all contribute 1 to the group determinant product.

\subsection{The degree-six representations} 
This leaves 4 representations of degree 6.
For  these we use an alternative presentation of $G$; writing $c=jt$,  where $j$ commutes with $t$, we have 
$$ c^4=j^4t^4=t, \quad  c^3=i^2j \Rightarrow   j=i^2c^3 $$
and we can take the three-generator form $G=\langle a,i,c \rangle$. Notice
$$ c^6=j^6t^6=j^2=i^2,\quad cac^{-1}=a^{-2}=a^5,\quad cic^{-1}=i^{-1} $$
giving the three-generator presentation
$$ G=\langle a, i, c \; \vert\; a^7=i^4=1, \;c^6=i^2, \; iai^{-1}=a, \; cic^{-1}=i^{-1},\; cac^{-1}=a^5\rangle. $$
Hence, since $i^2$ commutes with $c$,  we can write
$$ a^r i^u j^v t^w= a^r i^{u+2v} c^{3v+4w }, $$
reducing the power on $c$ mod 6 using $c^6=i^2$ and then on $i$ mod 4 using $i^4=1$.
That is, we can reduce an element  \eqref{form} in the group ring to the form
$$ f_0(a,i)+ f_1(a,i)c +  f_2(a,i)c^2+f_3(a,i)c^3+f_{4}(a,i)c^4+f_{5}(a,i)c^5. $$
For our element the six polynomials are
\begin{align*}
f_0(a,i)={}&
(-2+2a+3a^2-5a^4+4a^5-4a^6)
+(-2+2a^2-2a^3+a^4-a^5-a^6)i\\
&+(2-4a-a^3+4a^4-5a^5+a^6)i^2
+(2-2a-2a^5-a^6)i^3,\\
f_1(a,i)={}&
(1-a-2a^2+a^3-2a^4-a^5+a^6)
+(1-3a^2+6a^3-3a^4-3a^5-a^6)i\\
&+(-1-a^3-a^6)i^2
+(-2+3a^2-8a^3+2a^4+2a^5)i^3,\\
f_2(a,i)={}&
(-2-a+a^2-a^3+a^4+2a^5-3a^6)
+(-2-a+2a^5-2a^6)i\\
&+(-a-2a^2-4a^4+3a^5+a^6)i^2
+(2-a-a^2-2a^3-2a^4-2a^5+3a^6)i^3,\\
f_3(a,i)={}&
(-1-a^2+a^3-a^4-a^6)
+(-1+a-3a^2+a^3-2a^4+4a^5-3a^6)i\\
&+(-a+a^2-3a^3+a^4-a^5)i^2
+(-1-a+2a^2-a^3-4a^5+2a^6)i^3,\\
f_4(a,i)={}&
(-4+4a+a^2-4a^3-a^4+2a^5-a^6)
+(-2+3a-4a^3-a^4+2a^5-a^6)i\\
&+(3-5a-5a^2+8a^3-a^4-2a^5-a^6)i^2
+(-2a-3a^2+4a^3-2a^5)i^3,\\
f_5(a,i)={}&
(-1+a^2-3a^3+a^4-a^6)
+(-5+2a+a^2-a^3-a^4+a^5)i\\
&+(-a-a^2+a^3-a^4-a^5)i^2
+(4-3a-2a^2+a^3-3a^5)i^3.
\end{align*}
For  $\lambda =\pm 1,\pm \text{i}$ we set
$$ A=\text{diag} (\om_7,\om_7^3,\om_7^2,\om_7^6,\om_7^4,\om_7^5),\quad B_{\lambda}=\text{diag}( \lambda, \lambda^{-1},  \lambda, \lambda^{-1}, \lambda, \lambda^{-1}) $$
and the weighted cyclic shift $e_1\mapsto e_2 \mapsto \cdots \mapsto e_6 \mapsto \lambda^2 e_1$ matrix
$$ C_{\lambda}= \begin{pmatrix} 0 & 0 & 0 & 0 & 0 & \lambda^2 \\ 1 & 0 & 0 & 0 & 0 & 0 \\ 0 & 1 & 0 & 0 & 0 & 0 \\ 0 & 0 & 1 & 0 & 0 & 0  \\ 0& 0 & 0 & 1 & 0 & 0   \\0& 0 &0 & 0 & 1 & 0  \end{pmatrix}. $$
For  $\lambda =\pm 1,\pm \text{i}$ one can check that the assignments
\be \label{6mats} \rho_{\lambda}(a)=A,\quad \rho_{\lambda}(i)=B_{\lambda}, \quad \rho_{\lambda}(c)=C_{\lambda} \ee
satisfy the relations for $G$ and give the four degree-six  representations. The six eigenspaces of $A$ are distinct lines, and $C_{\lambda}$ permutes them transitively. Thus each $\rho_{\lambda}$ is irreducible. On the $\om_7$-eigenline of $A$, $B_{\lambda}$ acts by $\lambda$, so these representations are pairwise inequivalent. The degree count proves completeness:
$$ 168=12\cdot 1^2+ 3\cdot 2^2+ 4\cdot 6^2. $$
These contribute
$\left( d_1 d_{-1} d_{\text{i}} d_{-\text{i}}\right)^6$ to the group determinant, where
$$ d_{\lambda}:= \det \left( \sum_{s=0}^5 f_s(A,B_\lambda) C_{\lambda}^s \right).$$
Notice that the  $f_s(A,B_\lambda)$ will be diagonal matrices with entries
$f_s\left(\om_7^{3^k \text{mod} 7},\lambda^{(-1)^k}\right)$, $k=0, \ldots ,5$.
For $1\leq s\leq 5$, right multiplication by  $C_{\lambda}^s$ shifts the entries of $f_s(A,B_{\lambda})$  off the main diagonal and multiplies those that wrap around by $\lambda^2$. The  resulting matrices 
$\sum_{s=0}^5 f_s(A,B_{\lambda})C_{\lambda}^s$ are not themselves particularly enlightening, but taking the determinant and reducing using $1+\om_7+\cdots + \om_7^6=0$
we get
$$ d_1=-1,\quad d_{-1}=1, \quad d_{\text{i}}=8+3\text{i}\eta,\quad d_{-\text{i}}=8-3\text{i}\eta, $$
where $\eta$ is the quadratic Gauss sum (see for example \cite[p.\ 199]{Lidl})
$$ \eta = \om_7+\om_7^2+\om_7^4-\om_7^3-\om_7^5-\om_7^6=\sum_{n=1}^6 \left(\frac{n}{7}\right)\om_7^n =\text{ i}\sqrt{7}. $$
Hence 
$$ d_{\text{i}}=8-3\sqrt{7}, \quad d_{-\text{i}}=8+3\sqrt{7},\quad \quad \left(d_1d_{-1}d_{\text{i}}d_{-\text{i}}\right)^6=(-1)^6=1, $$
and the contribution from these four representations is  again 1.

\section{$-71$ is not a group determinant for $Q_{56}$}

We show the following:

\begin{lemma} If $p$ is an odd  prime and $d$ an odd square-free integer in $S(Q_{8p})$ with $p\nmid d$, 
then $d\equiv 1\pmod 8$ and the Legendre symbol $\left(\frac{d}{p}\right)=1$.
\end{lemma}
Since $\left(\frac{-71}{7}\right)=\left(\frac{-1}{7}\right)=-1$ we immediately see that $-71\not\in S(Q_{56})$.

\begin{proof} For the dicyclic group,
$$ Q_{4n} = \langle x,y \; \vert \; x^{2n}=1, y^2=x^n, yxy^{-1}=x^{-1}\rangle,   $$
we can write the elements in the group ring in the form
$ f(x)+yg(x)$ for some
$$ f(x)=\sum_{j=0}^{2n-1}a_jx^j,\; g(x)=\sum_{j=0}^{2n-1}b_jx^j  \in \mathbb Z [x].$$
In \cite{bishnu1} it was shown that the group determinant takes the form
$$ D_{Q_{4n}}(f(x)+yg(x))= \prod_{z^{2n}=1}\left( f(z)f(z^{-1})-z^ng(z)g(z^{-1})\right). $$
Hence for $Q_{8p}$ we can write
$$ D_{Q_{8p}}(f(x)+yg(x))= D_1D_2A_1^2 A_2^2 B_1^2 B_2^2 $$
where $D_1,\ldots,B_2$ are the integers
\begin{align*}
D_1& =f(1)^2-g(1)^2 \\
D_2& =f(-1)^2-g(-1)^2 \\
A_1& =\prod_{j=1}^{m} \left( |f(\om_p^j)|^2 -|g(\om_p^j)|^2 \right) \\
A_2&= \prod_{j=1}^{m} \left( |f(-\om_p^j)|^2 -|g(-\om_p^j)|^2 \right) \\
B_1&= |f(\text{i})|^2+|g(\text{i})|^2\\
B_2 & =\prod_{j=1}^{p-1} \left( |f(\text{i}\om_p^j)|^2 + |g(\text{i}\om_p^j)|^2\right),
\end{align*}
where $\om_p=e^{2\pi \text{i}/p}$ and $m=\frac{1}{2}(p-1)$.

Since $d$ is square-free, we must have 
$$D_1D_2=d, \quad A_1,A_2=\pm 1, \quad B_1,B_2=1. $$
Clearly then, $f(1),f(-1)$ and $g(1), g(-1)$ must be of opposite parity.
Switching $f$ and $g,$ we can assume that  $f(1)$ is odd and $g(1)$ is even. 
Since $|\text{i}-1|_2<1$ we have $|f(\text{i})|^2\equiv f(1)^2\equiv 1 \mod 2$, $|g(\text{i})|^2\equiv g(1)^2\equiv 0\mod 2$,  and $B_1=1$
gives $f(\text{i})=\pm 1,\pm \text{i}$, $g(\text{i})=0$ and $g(x)=(x^2+1)g_1(x)$. 

Notice that  
$$g(1)=2g_1(1)\equiv 2g_1(-1)= g(-1)\mod 4$$ 
and $g(1)^2\equiv g(-1)^2\mod 8$.
Since $f(1)^2\equiv 1\equiv f(-1)^2\mod 8$ we get $D_1\equiv D_2\mod 8$ and 
$$d\equiv D_1^2\equiv 1\mod 8. $$

Since $|1-\om_p|_p<1$ and
$$ A_1\equiv (f(1)^2-g(1)^2)^{m}, \; A_2\equiv (f(-1)^2-g(-1)^2)^{m} \mod 1-\om_p, $$
are integers, by Euler's criterion we get
$$ A_1A_2 \equiv D_1^{m}D_2^{m}=d^{m} \equiv \left(\frac{d}{p}\right)\mod p. $$

Suppose that $\left(\frac{d}{p}\right)=-1$. Then 
\be \label{diff} A_1A_2=-1 \quad \Rightarrow \quad (A_1,A_2)=(1,-1) \text{ or } (-1,1).\ee

Consider the polynomial
$$ G(x)=\prod_{j=1}^{m}\left( f(x\om_p^j)f(x\om_p^{-j}) -g(x\om_p^j)g(x\om_p^{-j})\right). $$
The coefficients of $G(x)$ are algebraic integers in $\mathbb Q (\om_p)$.  Each automorphism $\om_p\mapsto \om_p^k$, $1\leq k\leq p-1,$ just permutes the set of pairs $\{j, -j\}$ mod $p$ in the product and so fixes  $G(x)$. Hence the coefficients are rational and $G(x)$ is in $\mathbb Z [x]$.  Observe that $G(1)=A_1$, $G(-1)=A_2.$ Applying Cauchy-Schwarz
\begin{align*}
|G(\text{i})|^2 & = \prod_{j=1}^{m} \left| f(\text{i}\om_p^j)f(\text{i}\om_p^{-j})- g(\text{i}\om_p^j)g(\text{i}\om_p^{-j})\right|^2 \\
& \leq \prod_{j=1}^{m}\left( |f(\text{i}\om_p^j)|^2+|g(\text{i}\om_p^j)|^2\right)\left( |f(\text{i}\om_p^{-j})|^2+|g(\text{i}\om_p^{-j})|^2\right)=B_2=1,
\end{align*}
and $G(\text{i})=\pm 1$ or $\pm \text{i}$ or $0$. But $f(\text{i})=\pm 1,\pm \text{i}$, $g(\text{i})=0$, so
$$G(\text{i})\equiv (f(\text{i})^2-g(\text{i})^2 )^{m} \equiv \pm 1 \mod 1-\om_p, $$
and $p\mid |G(\text{i})\mp 1|^2$ forces $G(\text{i})=\pm 1$. 
So $G(x)=\pm 1 + (x^2+1)G_1(x)$ and 
$$A_1-A_2=2(G_1(1)-G_1(-1))\equiv 0\mod 4, $$
contradicting \eqref{diff}. Therefore $\left(\frac{d}{p}\right)=1$.
\end{proof}

\section*{Acknowledgement}
This work was supported in part by a grant of access to OpenAI models through the ChatGPT for Academic Researchers program. We used ChatGPT-6.3 Astra to discover the counterexample verified here and ChatGPT-5.6 Sol  to obtain  the alternative group presentation and representations in Section 2.

\end{document}